\documentclass[11pt,reqno]{amsart}

\usepackage[T1]{fontenc}
\usepackage{lmodern}
\usepackage{microtype}
\usepackage{amsmath,amssymb,mathtools}
\usepackage{enumitem}
\usepackage{xcolor}
\usepackage{hyperref}
\usepackage[nameinlink,noabbrev]{cleveref}

\hypersetup{
  colorlinks=true,
  linkcolor=blue!45!black,
  citecolor=blue!45!black,
  urlcolor=blue!45!black,
  pdfauthor={Xinan Dai, Wenhao Deng, Yingdong Shi, Tailin Wu, Yuchen Yang},
  pdftitle={The Borel complexity of conjugacy for minimal compact systems}
}

\setlist[enumerate]{leftmargin=2.1em,itemsep=0.25em,topsep=0.4em}
\setlist[itemize]{leftmargin=2.1em,itemsep=0.25em,topsep=0.4em}
\allowdisplaybreaks
\numberwithin{equation}{section}

\newtheorem{theorem}{Theorem}[section]
\newtheorem{lemma}[theorem]{Lemma}
\theoremstyle{definition}
\newtheorem{definition}[theorem]{Definition}

\newcommand{\N}{\mathbb N}
\newcommand{\Z}{\mathbb Z}
\newcommand{\Qcube}{\mathcal Q}
\newcommand{\K}{\mathcal K}
\newcommand{\MinComp}{\mathrm{MinComp}}
\newcommand{\Egrp}{E_{\mathrm{grp}}}
\newcommand{\LCut}{\operatorname{LCut}}
\newcommand{\Iso}{\operatorname{Iso}}
\newcommand{\diam}{\operatorname{diam}}
\newcommand{\cl}{\overline}
\newcommand{\acts}{\curvearrowright}
\newcommand{\homeo}{\cong}
\newcommand{\dynconj}{\cong_{\mathrm{dyn}}}

\title[Conjugacy of minimal compact systems]{The Borel complexity of conjugacy for minimal compact systems}
\author{Xinan Dai}
\address{College of Future Information Technology,
Fudan University, Shanghai, China}
\curraddr{Department of Artificial Intelligence,\newline
School of Engineering, Westlake University, Hangzhou, China}
\email{xndai23@m.fudan.edu.cn}

\author{Wenhao Deng}
\address{University of Glasgow, Glasgow, United Kingdom}
\curraddr{Department of Artificial Intelligence,\newline
School of Engineering, Westlake University, Hangzhou, China}
\email{dengwenhao@westlake.edu.cn}

\author{Yingdong Shi}
\address{School of Information Science and Technology,
ShanghaiTech University, Shanghai, China}
\email{shiyd2023@shanghaitech.edu.cn}

\author{Tailin Wu}
\address{Department of Artificial Intelligence,\newline
School of Engineering, Westlake University, Hangzhou, China}
\email{wutailin@westlake.edu.cn}

\author{Yuchen Yang}
\address{Department of Artificial Intelligence,\newline
School of Engineering, Westlake University, Hangzhou, China}
\email{yangyuchen@westlake.edu.cn}
\date{}


\begin{document}

\begin{abstract}
We prove that topological conjugacy of minimal compact metrizable systems is Borel bireducible with the universal orbit equivalence relation of Polish group actions, establishing the degree predicted by Sabok's conjecture. We construct a Borel reduction from homeomorphism of compacta by encoding each compactum in the nondegenerate connected components of a minimal system. A relative extension theorem supplies measure-preserving homeomorphisms between the corresponding continua. Hall's theorem then gives permutations of representatives in finite equal-mass partitions, with approximation errors tending uniformly to zero. We realize these permutations as symmetries of a fixed Cantor minimal system, each commuting with the dynamics, and extend them to conjugacies through the closure of a graph defined by an observable. Conversely, the topology of any nondegenerate component recovers the original compactum.
\end{abstract}

\maketitle

\section{Introduction}

A compact system is a pair $(X,T)$ consisting of a nonempty compact metrizable space $X$ and a homeomorphism $T:X\to X$. We call it minimal if every orbit is dense. Two systems $(X,T)$ and $(Y,S)$ are topologically conjugate if there is a homeomorphism $h:X\to Y$ with $hT=Sh$. We determine the complexity of this classification problem for minimal systems.

We use Borel reducibility to compare classification problems. For equivalence relations $E$ and $F$ on standard Borel spaces, we write $E\leq_B F$ if a Borel map $f$ satisfies
\[
 x\mathrel E y\quad\Longleftrightarrow\quad f(x)\mathrel F f(y).
\]
We write $E\sim_B F$ when both reductions hold. Fix an equivalence relation $\Egrp$ that is complete, under Borel reducibility, among orbit equivalence relations induced by Borel actions of Polish groups; see \cite{BeckerKechris,Gao}.

Zielinski proved that homeomorphism of compact metrizable spaces has degree $\Egrp$ \cite[Theorem~1]{Zielinski}. Rosendal and Zielinski obtained the same degree for homeomorphic isomorphism of compact metrizable structures, that is, compact spaces equipped with countably many closed finitary relations \cite[Section~2]{RosendalZielinski}. Regard $(X,T)$ as the compact metrizable structure $(X,\Gamma_T)$, where $\Gamma_T\subseteq X^2$ is the closed graph of $T$. Homeomorphic isomorphism of these structures is exactly topological conjugacy, so their result gives a Polish group orbit upper bound for conjugacy of compact systems.

Minimality imposes a substantial extra requirement: a topological code must coexist with dynamics in which every orbit visits every open set. Li and Peng proved that conjugacy of minimal compact systems is not classifiable by countable structures and is Borel reducible to a Polish group orbit relation \cite[Sections~1 and~9]{LiPeng}. Here classification by countable structures means Borel reducibility to isomorphism of countable structures in a countable language. They stated a conjecture attributed to Sabok that the Polish group upper bound is sharp \cite[Section~10]{LiPeng}; Vejnar subsequently described the exact degree as still open \cite[Section~1]{Vejnar}.

Let $\Qcube=[0,1]^{\N}$ be the Hilbert cube, where $\N=\{0,1,\ldots\}$, and let $\K(\Qcube)$ be its hyperspace of nonempty compact subsets with the Vietoris topology. We write $K\homeo L$ for homeomorphism of compacta and $(X,T)\dynconj(Y,S)$ for conjugacy. The standard Borel space $\MinComp$ of shift-coded minimal compact systems, and its conjugacy relation $\cong_{\mathrm{MC}}$, are defined in \Cref{sec:setup}. Our main result is the following.

\begin{theorem}\label{thm:main}
Topological conjugacy $\cong_{\mathrm{MC}}$ of minimal compact systems satisfies
\[
 \cong_{\mathrm{MC}}\sim_B\Egrp.
\]
More precisely, there is a Borel map
\[
 \K(\Qcube)\longrightarrow\MinComp,
 \qquad K\longmapsto Z_K,
\]
such that
\[
 K\homeo L\quad\Longleftrightarrow\quad
 (Z_K,\sigma|_{Z_K})\dynconj(Z_L,\sigma|_{Z_L}).
\]
The conjugacy relation here is unpointed: the systems carry no distinguished point or additional marked structure.
\end{theorem}

Thus minimality preserves the full classification complexity of compacta at the level of Polish group orbit relations. We first construct convenient models $(Y_K,H_K)$ and then place them, Borelly in $K$, in the fixed shift presentation displayed in the theorem. The existing upper bound supplies the reverse reduction.

\subsection{Related work}

The underlying phase space affects the complexity of conjugacy. Camerlo and Gao proved that conjugacy of homeomorphisms of the Cantor space is complete for classification by countable structures \cite[Theorem~5(i), p.~511]{CamerloGao}. Pointed conjugacy additionally requires the conjugacy to carry one specified point to another. Kaya proved that pointed Cantor minimal conjugacy has the degree of equality of countable sets of reals, represented by real sequences with the same range. This relation also gives a lower bound for unpointed Cantor minimal conjugacy \cite[Theorems~1.1 and~1.2]{Kaya}. For the class of unpointed Cantor minimal systems, Deka, Garc\'ia-Ramos, Kasprzak, Kunde, and Kwietniak have announced non-Borelness; Vejnar records this result in \cite[Section~1]{Vejnar}.

For the Hilbert cube, Bruin and Vejnar obtained the universal Polish group orbit degree \cite[Section~4]{BruinVejnar}. The fixed points used in their topological encoding explain a difficulty introduced by minimality: a nontrivial minimal system has no fixed point at which to place a code.

A different line of work constructs minimal extensions with nontrivial fibers. Floyd gave an extension of an odometer whose fibers are points or intervals \cite{Floyd}. Gjerde and Johansen described Floyd's construction and extended it to arbitrary Cantor minimal systems \cite[Sections~3.1--3.2 and Proposition~7, pp.~91--97]{GjerdeJohansen}. Deeley, Putnam, and Strung replaced the interval by any compact space carrying an invertible iterated function system \cite[Theorem~1.5]{DPS}: here one has finitely many injective contractions whose images cover that space. These constructions provide minimal systems with prescribed fibers. A classification reduction requires the additional implication that homeomorphic fiber spaces yield conjugate systems.

Vejnar's results make this distinction precise. A \emph{cantoroid} is a nonempty compact metrizable space without isolated points whose singleton connected components are dense. It is \emph{tame} if, for every $\varepsilon>0$, only finitely many nondegenerate (that is, nonsingleton) components have diameter at least $\varepsilon$ \cite[Definition~4.1]{Vejnar}. Vejnar proved that homeomorphism of tame cantoroids has degree $\Egrp$, whereas conjugacy of minimal homeomorphisms on tame cantoroids other than the Cantor space is Borel \cite[Theorems~4.2 and~4.6]{Vejnar}. Thus the complexity of the phase spaces alone does not yield the required dynamical reduction. We address the extension of homeomorphisms to conjugacies as part of the construction.

\subsection{The construction}

A continuum is a nonempty connected compact metrizable space. We construct a continuum $D_K$ whose topology determines $K$ and equip it with an atomless measure so that every homeomorphism $K\to L$ gives a measure-preserving homeomorphism $D_K\to D_L$. For the first property, we use Zielinski's construction by adjoining isolated points \cite[Proposition~1]{Zielinski}: we add isolated points accumulating exactly on $K$, embed the resulting compactum in the Hilbert cube, and glue four copies of the cube along it. The images of the added isolated points are exactly the local cut points of the quotient. Their accumulation set recovers $K$. For the second property, we apply the relative measure-preserving extension theorem of Oxtoby and Prasad \cite[Theorem~4, p.~491]{OxtobyPrasad}.

The measure allows us to pass from homeomorphisms to finite permutations. Equal-mass partitions of vanishing mesh and Hall's theorem \cite{Hall} give permutations whose matched representatives approximate a given measure-preserving homeomorphism uniformly. We then construct one Cantor minimal system $(X,T)$ whose symmetries commuting with $T$ realize every sequence of these permutations. The freedom to choose a permutation independently at each scale is the reason for using a product of finite symmetric groups.

We place the continuum over a Cantor partial transversal $F\subseteq X$, meaning that the sets $T^nF$, $n\in\Z$, are pairwise disjoint. A continuous observable on $X\setminus F$ has all of $D_K$ as its cluster set at each point of $F$. We code each point outside the orbit of $F$ by the values of the observable along its orbit and take the closure of the graph of this coding map. This closure is a minimal extension of $(X,T)$ with singleton fibers off the orbit of $F$ and fibers homeomorphic to $D_K$ on that orbit. Since $X$ is zero-dimensional, the latter fibers are exactly the nondegenerate connected components.

We prove an asymptotic extension lemma that turns the matching permutations into conjugacies of these graph closures. In the reverse direction, a conjugacy carries a nondegenerate component onto a nondegenerate component. Its restriction to that component preserves the component's local cut points; taking their accumulation set yields a homeomorphism of the original compacta. Finally, we verify the Borel object map in a fixed shift presentation. The maps defining the objects are Borel; the homeomorphisms and matching permutations enter only as witnesses of the forward implication.

The continua, fixed Cantor minimal system, and its extensions are constructed in \Cref{sec:encoding,sec:fixedsystem,sec:almost-one-to-one}, respectively. We prove the reduction in \Cref{sec:reduction} and discuss further questions in \Cref{sec:limitations}.

\section{Preliminaries}\label{sec:setup}

We equip $\Qcube$ with the metric
\[
 d_{\Qcube}(x,y)=\sum_{n=0}^{\infty}2^{-n-1}|x_n-y_n|.
\]
For any compact metric space $Z$, we write $\K(Z)$ for its hyperspace of nonempty compact subsets. Its Vietoris topology has the Borel structure generated by the sets $\{A:A\cap U\neq\varnothing\}$ with $U\subseteq Z$ open. We use these sets to test Borel measurability of compact-valued maps \cite[Sections~4.F and~12.C]{Kechris}.

Let $\sigma$ be the left shift, $(\sigma z)_n=z_{n+1}$, on a two-sided sequence space, and put
\[
 \MinComp=\{Z\in\K(\Qcube^{\Z}):\sigma[Z]=Z
       \text{ and }(Z,\sigma)\text{ is minimal}\}.
\]
This is a $G_\delta$ subset of $\K(\Qcube^{\Z})$ \cite[Fact~2.1(1)]{LiPeng}. In terms of a fixed countable base $(U_i)_i$ of $\Qcube^{\Z}$, minimality is expressed by the criterion that, whenever $Z\cap U_i\neq\varnothing$, there is a finite set $J\subseteq\Z$ such that
\[
 Z\subseteq\bigcup_{n\in J}\sigma^n[U_i].
\]
Every compact system has a shift presentation: if $\iota:X\to\Qcube$ is an embedding, then $x\mapsto(\iota(T^nx))_{n\in\Z}$ conjugates it to its image under $\sigma$. For $Z,Z'\in\MinComp$, write $Z\cong_{\mathrm{MC}}Z'$ if there is a homeomorphism $h:Z\to Z'$ satisfying
\[
 h\circ\sigma|_Z=\sigma|_{Z'}\circ h.
\]

We write $\Iso(A)$ for the isolated points of a space $A$ and $A'$ for its derived set, consisting of its accumulation points. A closed subset $A\subseteq\Qcube$ is a $Z$-set if the identity map of $\Qcube$ can be uniformly approximated by continuous maps into $\Qcube\setminus A$; see \cite[Chapter~6]{vanMill}. We use product Lebesgue measure $\lambda$ on $\Qcube$.

\section{A continuum encoding of compacta}\label{sec:encoding}

\subsection{Adjoining isolated points}\label{sec:isolated-points}

We use Zielinski's construction $I(K,K)$, in which a sequence of isolated points accumulates on the whole compactum \cite[Proposition~1]{Zielinski}. Its placement in a measure-zero $Z$-set will allow a measure-preserving extension.

Fix the embedding
\[
 e:\Qcube\times[0,1]\longrightarrow\Qcube,
 \qquad
 e(x,t)=(t,x_0,0,x_1,0,x_2,0,\ldots).
\]
Its image is closed and has product measure zero. It is a $Z$-set: given $\varepsilon>0$, choose a sufficiently large $r\geq1$ and let the continuous map $P_r:\Qcube\to\Qcube$ replace coordinate $2r$ by $1$. Then $P_r[\Qcube]$ misses $e[\Qcube\times[0,1]]$, while $P_r$ is uniformly within $2^{-2r-1}<\varepsilon$ of the identity.

The Kuratowski--Ryll-Nardzewski selection theorem gives Borel maps $s_n:\K(\Qcube)\to\Qcube$ with $s_n(K)\in K$ and $\{s_n(K):n\in\N\}$ dense in $K$ \cite[Theorem~12.13]{Kechris}. Choose a pairing function $\langle\cdot,\cdot\rangle:\N^2\to\N$ and put
\[
  t_{\langle n,r\rangle}(K)=s_n(K).
\]
Thus every selector occurs at arbitrarily large indices. Define
\[
 K^*=e[K\times\{0\}],
 \qquad
 d_m(K)=e\bigl(t_m(K),2^{-m-1}\bigr),
\]
and
\[
 I_K=\{d_m(K):m\in\N\},
 \qquad
 A_K=K^*\cup I_K.
\]

\begin{lemma}[Extension of homeomorphisms]\label{lem:isolated-points}
The assignment $K\mapsto A_K$ is Borel and satisfies
\[
 A_K'=K^*,
 \qquad
 \Iso(A_K)=I_K,
 \qquad
 \cl{I_K}\setminus I_K=K^*\homeo K.
\]
Moreover,
\[
 K\homeo L\quad\Longleftrightarrow\quad A_K\homeo A_L.
\]
\end{lemma}

\begin{proof}
Compactness of $A_K$ follows from compactness of $K$ and the fact that the added heights tend to zero. Each positive height is isolated, so every $d_m(K)$ is isolated. Every tail of $(t_m(K))_m$ is dense in $K$, so each point of $K^*$ is an accumulation point of $I_K$. This proves the three identities.

For an open set $U\subseteq\Qcube$, the condition $A_K\cap U\neq\varnothing$ is the disjunction of $K^*\cap U\neq\varnothing$ and $d_m(K)\in U$ for some $m$. The first is the inverse image of a Vietoris open set under the continuous map $K\mapsto K^*$; the second is a countable union of Borel conditions. Thus $K\mapsto A_K$ is Borel.

Suppose $h:K\to L$ is a homeomorphism. We extend it to the zero-height copies by $e(a,0)\mapsto e(h(a),0)$ and match the isolated points by back-and-forth. At stage $r$, take the least unmatched source index $m$ and choose an unused target index $n\geq r$ such that
\[
 d_{\Qcube}\bigl(h(t_m(K)),t_n(L)\bigr)<2^{-r}.
\]
Then take the least unmatched target index $n$ and choose an unused source index $m\geq r$ satisfying the same inequality. Every tail of the selector sequence is dense, and $h$ carries dense subsets of $K$ to dense subsets of $L$, so both choices are possible. Alternation produces a bijection $\pi:\N\to\N$.

Define $\widehat h(e(a,0))=e(h(a),0)$ and
$\widehat h(d_m(K))=d_{\pi(m)}(L)$. If $d_{m_i}(K)\to e(a,0)$ along distinct points, their matching stages tend to infinity. Since $\pi$ is a bijection, $\pi(m_i)\to\infty$ as well. We have $t_{m_i}(K)\to a$ and $2^{-\pi(m_i)-1}\to0$, while the matching inequalities give
\[
 d_{\Qcube}\bigl(h(t_{m_i}(K)),t_{\pi(m_i)}(L)\bigr)\longrightarrow0.
\]
Consequently, $\widehat h(d_{m_i}(K))\to e(h(a),0)$.
Together with continuity on the remainder and at isolated points, this proves that $\widehat h$ is continuous. It is a bijection between compact Hausdorff spaces, hence a homeomorphism.

Conversely, derived sets are topological invariants. A homeomorphism $A_K\to A_L$ restricts to a homeomorphism $A_K'=K^*\to A_L'=L^*$, and therefore $K\homeo L$.
\end{proof}

\subsection{Gluing four Hilbert cubes}\label{sec:gluing}

The use of local cut points to recognize an embedded compactum is related to the observation about attaching stars following \cite[Proposition~1]{Zielinski}. The quotient below also supports the measure-preserving extension needed for the finite matchings.

Let
\[
 W=\Qcube\times\{0,1,2,3\}.
\]
For each $a\in A_K$, identify the four points $(a,i)$, $i<4$, and make no other identifications. Denote the quotient by
\[
 D_K=W/{\sim_{A_K}},
 \qquad
 q_K:W\longrightarrow D_K.
\]
Write $\Sigma_K=q_K[A_K\times\{0\}]$ for the common image of the four copies of $A_K$. For a nonempty compact set $A\subseteq\Qcube$, define
\[
 \rho_A\bigl((x,i),(y,j)\bigr)
 =
 \begin{cases}
  d_{\Qcube}(x,y),& i=j,\\[2mm]
  \displaystyle\min_{a\in A}
  \bigl(d_{\Qcube}(x,a)+d_{\Qcube}(y,a)\bigr),& i\neq j.
 \end{cases}
\]

\begin{lemma}[Metric quotient]\label{lem:metric-quotient}
The function $\rho_A$ is a continuous pseudometric. Its zero classes are the sets $\{(a,i):i<4\}$ for $a\in A$, together with the singletons $\{(x,i)\}$ for $x\notin A$. Its metric quotient has the quotient topology induced from $W$. In particular, for $A=A_K$, the space $D_K$ is a locally path-connected continuum.
\end{lemma}

\begin{proof}
Assign cost $d_{\Qcube}$ to travel within a copy of $\Qcube$ and cost zero to switching copies at a point of $A$. The induced pseudometric is $\rho_A$: for points in different copies, a route through one point of $A$ attains the displayed minimum, and the triangle inequality for $d_{\Qcube}$ shows that further switches cannot lower it. Its zero classes are exactly the prescribed identifications.

The function
\[
 (x,y,A)\longmapsto
 \min_{a\in A}\bigl(d_{\Qcube}(x,a)+d_{\Qcube}(y,a)\bigr)
\]
is continuous on $\Qcube\times\Qcube\times\K(\Qcube)$. Consequently, $\rho_A$ is continuous on $W\times W$ for every $A$. The metric quotient is compact and Hausdorff. The canonical bijection from the topological quotient of $W$ by the zero classes of $\rho_A$ to the metric quotient is therefore a homeomorphism.

The four connected images of $\Qcube$ meet along the nonempty set $\Sigma_K$, so $D_K$ is connected. Here a basic product box is a product of nonempty relatively open intervals in $[0,1]$, all but finitely many of which equal $[0,1]$. Such a box $U\subseteq\Qcube$ remains path connected after removal of one point $a$. Given $x,y\in U\setminus\{a\}$, choose $z\in U$ outside the two affine lines through $(a,x)$ and $(a,y)$. Such a choice is possible because $U$ contains a two-dimensional rectangle in unrestricted coordinates. The two line segments joining $x$ to $z$ and $z$ to $y$ lie in the convex set $U$ and avoid $a$.

Every point outside $\Sigma_K$ has a neighborhood base consisting of sets $q_K[U\times\{i\}]$, where $U$ is a basic product box disjoint from $A_K$. At a point $q_K(a,i)\in\Sigma_K$, every neighborhood contains a set of the form
\[
 q_K[U\times\{0,1,2,3\}],
\]
where $U$ is a product box about $a$. This set is open and path connected because its four copies meet at the image of $a$. Such sets form a neighborhood base.
\end{proof}

\begin{definition}\label{def:local-cut}
A point $p$ of a locally connected metrizable space $Z$ is a \emph{local cut point} if some connected open neighborhood $U$ of $p$ has $U\setminus\{p\}$ disconnected. We write $\LCut(Z)$ for the set of local cut points of $Z$.
\end{definition}

\begin{lemma}[Recovery from local cut points]\label{lem:local-cut}
The quotient $D_K$ satisfies
\[
 \LCut(D_K)=q_K[I_K\times\{0,1,2,3\}],
 \qquad
 \cl{\LCut(D_K)}\setminus\LCut(D_K)\homeo K.
\]
Consequently, every homeomorphism $D_K\to D_L$ implies $K\homeo L$.
\end{lemma}

\begin{proof}
Let $a\in I_K$. Since $a$ is isolated in $A_K$, choose a connected open product box $U$ about $a$ with $U\cap A_K=\{a\}$. The saturated image $q_K[U\times\{0,1,2,3\}]$ is an open connected neighborhood of $q_K(a,0)$. Removing that point leaves four nonempty, pairwise disjoint, relatively open subsets, each homeomorphic to $U\setminus\{a\}$ and therefore path connected by \Cref{lem:metric-quotient}. Thus $q_K(a,0)$ is a local cut point.

A point outside $\Sigma_K$ has arbitrarily small neighborhoods obtained from product boxes in a single copy of $\Qcube$; their punctures are connected. Now let $a\in A_K'=K^*$. Every product box $V$ about $a$ contains a point $b\in A_K\setminus\{a\}$. Each copy of $V\setminus\{a\}$ is path connected, and their quotient images meet at $q_K(b,0)$. Hence $q_K[V\times\{0,1,2,3\}]\setminus\{q_K(a,0)\}$ is connected. The saturated images of these boxes therefore form a neighborhood base with connected punctures.

Any point having such a neighborhood base cannot be a local cut point. Indeed, suppose a connected open neighborhood $U$ had a separation $U\setminus\{p\}=A\sqcup B$ into nonempty relatively open sets. Both $A$ and $B$ accumulate at $p$: otherwise one would be a nonempty proper clopen subset of $U$. Every neighborhood of $p$ contained in $U$ therefore meets both sets, so its puncture cannot be connected.

We have proved that $\LCut(D_K)$ is exactly the image of $I_K$. The restriction $a\mapsto q_K(a,0)$ is a homeomorphism from $A_K$ onto $\Sigma_K$, so taking the closure adds precisely the image of $K^*$. This gives the second identity. Homeomorphisms preserve local cut points and closures, proving the final assertion.
\end{proof}

\subsection{Measure-preserving extensions and finite matchings}\label{sec:measure}

We write $d_{D_K}$ for the quotient metric induced by $\rho_{A_K}$.
For $i<4$, let $\lambda_i$ be the probability measure on $W$ obtained by pushing $\lambda$ forward under $x\mapsto(x,i)$, and define
\[
 \mu_K=(q_K)_*\left(\frac14\sum_{i<4}\lambda_i\right).
\]

\begin{lemma}[Measure-preserving extensions]\label{lem:measure-extension}
The measure $\mu_K$ is atomless and has full support. If $K\homeo L$, there is a measure-preserving homeomorphism
\[
 R:(D_K,\mu_K)\longrightarrow(D_L,\mu_L).
\]
Moreover, $K\mapsto D_K$ admits a Borel code as a compact subset of one fixed Hilbert cube.
\end{lemma}

\begin{proof}
A singleton in $D_K$ has a finite preimage in $W$, hence measure zero. If $O\subseteq D_K$ is nonempty and open, then $q_K^{-1}(O)$ contains a nonempty open subset of at least one copy of $\Qcube$. Product measure is positive on every nonempty open subset of $\Qcube$, so $\mu_K(O)>0$.

Oxtoby and Prasad proved that a $\lambda$-preserving homeomorphism between $Z$-sets in $\Qcube$ extends to a $\lambda$-preserving homeomorphism of $\Qcube$ \cite[Theorem~4, p.~491]{OxtobyPrasad}. Assume $K\homeo L$. By \Cref{lem:isolated-points}, there is a homeomorphism $g:A_K\to A_L$. Both sets are closed subsets of the fixed measure-zero $Z$-set $e[\Qcube\times[0,1]]$, hence are measure-zero $Z$-sets. Thus $g$ preserves the restrictions of $\lambda$ to $A_K$ and $A_L$. This extension theorem gives a $\lambda$-preserving homeomorphism $H:\Qcube\to\Qcube$ extending $g$. The map $(x,i)\mapsto(Hx,i)$ respects the identifications, descends to a homeomorphism $R:D_K\to D_L$, and preserves the averaged measures.

For the Borel code, let $\Qcube_D$ be a second Hilbert cube and fix a dense sequence $(w_m)_m$ in $W$. Continuity of the minimum defining $\rho_A$ shows that $(K,w,w')\mapsto\rho_{A_K}(w,w')$ is Borel. Since $\rho_A\leq2$, associate to a point $w\in W$ the sequence of distance coordinates
\[
 r_K(w)=\bigl(\tfrac12\rho_{A_K}(w,w_n)\bigr)_{n\in\N}\in\Qcube_D.
\]
If $r_K(w)=r_K(w')$, choose sampled points $w_{m_i}$ with $\rho_{A_K}(w,w_{m_i})\to0$. Equality of these coordinates gives
\[
 \rho_{A_K}(w',w_{m_i})=\rho_{A_K}(w,w_{m_i}),
\]
and hence $\rho_{A_K}(w,w')=0$. Thus $r_K$ separates the points of the metric quotient. For fixed $K$, the map $w\mapsto r_K(w)$ is continuous; since $W$ is compact and $(w_m)_m$ is dense,
\[
 r_K[W]=\cl{\{r_K(w_m):m\in\N\}}.
\]
It follows that $r_K$ induces a homeomorphism from $D_K$ onto this compact set. Each map $K\mapsto r_K(w_m)$ is Borel, and for every open set $U\subseteq\Qcube_D$,
\[
 r_K[W]\cap U\neq\varnothing
 \quad\Longleftrightarrow\quad
 \exists m\; r_K(w_m)\in U.
\]
The hit sets on the left generate the Borel structure of $\K(\Qcube_D)$, so $K\mapsto r_K[W]$ is a Borel compact-valued map. For the usual product metric on $\Qcube_D$, the triangle inequality also gives
\[
 d_{\Qcube_D}\bigl(r_K(w),r_K(w')\bigr)
 \leq\tfrac12\rho_{A_K}(w,w').
\]
Consequently, a mesh estimate in the quotient metric remains valid in the fixed realization.
\end{proof}

For each $j$, choose an equal-measure finite cylinder partition $\mathcal P_j$ of $\Qcube$ whose mesh tends to zero. Concretely, partition the first $m_j$ coordinates into $r_j$ equal half-open intervals, with a fixed convention at endpoints, and take $m_j,r_j\to\infty$. The coordinate contributions and the metric tail give
\[
 \operatorname{mesh}(\mathcal P_j)\leq \eta_j
 :=r_j^{-1}+2^{-m_j}\longrightarrow0.
\]
Put
\[
 M_j=|\mathcal P_j|,
 \qquad
 N_j=4M_j.
\]
Fix an ordering, independent of $K$, of the $N_j$ cylinders $P\times\{i\}$ with $P\in\mathcal P_j$ and $i<4$. Let $E^K_{j,a}$ be the image of the $a$th cylinder under $q_K$. Each restriction $q_K|_{\Qcube\times\{i\}}$ is an embedding, so these images are Borel. Define
\[
 C^K_{j,a}=E^K_{j,a}\setminus\bigcup_{b<a}E^K_{j,b},
 \qquad
 \mathcal C_j(K)=\{C^K_{j,a}:a<N_j\}.
\]
This assigns each point of $\Sigma_K$ to the least index $a$ for which it belongs to $E^K_{j,a}$. The images of distinct copies of $\Qcube$ overlap only on the measure-zero set $\Sigma_K$, while cylinders within one copy are disjoint. Thus the cells form a Borel partition of $D_K$, each of mass $1/N_j$, and satisfy
\[
 \max_{a<N_j}\diam C^K_{j,a}\leq\eta_j\longrightarrow0
\]
uniformly in $K$.

Since $A_K$ is contained in the $Z$-set $e[\Qcube\times[0,1]]$, it is nowhere dense. For each pair $(j,a)$, fix a sequence $(w_{j,a,\ell})_{\ell\in\N}$ dense in the relative interior of the corresponding cylinder in $W$. Let $\ell(K,j,a)$ be the least $\ell$ for which the $\Qcube$-coordinate of $w_{j,a,\ell}$ does not belong to $A_K$, and let
\[
  p^K_{j,a}=q_K(w_{j,a,\ell(K,j,a)})\in C^K_{j,a}.
\]
The least index exists because $A_K$ is nowhere dense. The membership relation on $\K(\Qcube)\times\Qcube$ is Borel, so $\ell(K,j,a)$ is Borel in $K$. Under the fixed realization from \Cref{lem:measure-extension}, the representative $p^K_{j,a}$ is the point $r_K(w_{j,a,\ell(K,j,a)})$. Thus we have a Borel map
\begin{equation}\label{eq:representative-borel}
 (K,j,a)\longmapsto p^K_{j,a}\in\Qcube_D.
\end{equation}

Write $S_N$ for the symmetric group on $\{0,\ldots,N-1\}$, with permutations composed as functions.

\begin{lemma}[Approximation by permutations]\label{lem:hall}
Let $R:(D_K,\mu_K)\to(D_L,\mu_L)$ be a measure-preserving homeomorphism. For every $j$ there is a permutation $\pi_j\in S_{N_j}$ such that
\[
 \gamma_j(a,\pi_j(a))>0,
 \qquad
 \gamma_j(a,b)=\mu_L\bigl(R[C^K_{j,a}]\cap C^L_{j,b}\bigr).
\]
Moreover,
\[
 \varepsilon_j(R)
 :=\max_{a<N_j}d_{D_L}\bigl(Rp^K_{j,a},p^L_{j,\pi_j(a)}\bigr)
 \longrightarrow0.
\]
\end{lemma}

\begin{proof}
Hall's theorem states that a finite bipartite graph has a matching covering its left side if every set of left vertices has at least as many neighbors \cite[Theorem~1, p.~27]{Hall}. Since $R$ is a homeomorphism, the sets $R[C^K_{j,a}]$ form a Borel partition of $D_L$. Measure preservation and the equal cell masses imply that every row and every column of $\gamma_j$ has sum $1/N_j$. Let $A$ be a set of rows and let $N(A)$ be the columns meeting their positive support. The mass $|A|/N_j$ leaving those rows must enter $N(A)$, whose total capacity is $|N(A)|/N_j$. Thus $|N(A)|\geq|A|$. Hall's theorem gives a perfect matching, hence a permutation $\pi_j$ supported on positive entries.

For a matched pair choose
\[
 y\in R[C^K_{j,a}]\cap C^L_{j,\pi_j(a)}.
\]
Then
\[
 d_{D_L}\bigl(Rp^K_{j,a},p^L_{j,\pi_j(a)}\bigr)
 \leq
 \diam R[C^K_{j,a}]+\diam C^L_{j,\pi_j(a)}.
\]
The second term tends uniformly to zero. Uniform continuity of $R$, together with the uniform shrinking of the source cells, does the same for the first. Taking the maximum proves the claim.
\end{proof}

\section{A fixed Cantor minimal system}\label{sec:fixedsystem}

We now realize all the finite matching permutations as symmetries commuting with the dynamics of one minimal system. Put
\[
 \Gamma_j=S_{N_j},
 \qquad
 G=\prod_{j=0}^{\infty}\Gamma_j,
 \qquad
 G_r=\prod_{j<r}\Gamma_j.
\]
We give the finite groups the discrete topology and $G$ the product topology.

\begin{lemma}[Words with prescribed products]\label{lem:word-product}
Let $H$ be a finite group, let $V$ be a finite nonempty set, and let $d:V\to H$ be a map whose image generates $H$. Fix $v_-,v_+\in V$. For every $q\in H$ there is a word $v_1\cdots v_\ell$ over $V$ such that $\ell\geq2$, $v_1=v_-$, $v_\ell=v_+$, every member of $V$ occurs, and
\[
 d(v_1)\cdots d(v_\ell)=q.
\]
\end{lemma}

\begin{proof}
Choose a word $v_1\cdots v_s$ with $s\geq2$, $v_1=v_-$, $v_s=v_+$, and containing every member of $V$. Put $p=d(v_1)\cdots d(v_{s-1})$. The submonoid generated by $d[V]$ is all of $H$, because $x^{-1}=x^{\operatorname{ord}(x)-1}$ for every $x\in H$. Here the empty word is allowed and has product $1$. Thus $p^{-1}qd(v_+)^{-1}$ is the product of a possibly empty word over $d[V]$. Insert a corresponding word over $V$ immediately before $v_+$. The total product is
\[
 p\bigl(p^{-1}qd(v_+)^{-1}\bigr)d(v_+)=q.
\]
\end{proof}

\begin{theorem}[A minimal skew product]\label{thm:fixedsystem}
There exist a Cantor minimal system $(X,T)$, a continuous free left action
\[
 L:G\acts X
\]
commuting with $T$, and continuous coordinate maps $\kappa_j:X\to\Gamma_j$ such that
\[
  \kappa_j(L_hx)=h_j\kappa_j(x)
  \qquad(h=(h_j)_j\in G).
\]
There also exist a nowhere dense, $G$-invariant Cantor set $F\subseteq X$, with
\[
 T^mF\cap T^nF=\varnothing\qquad(m\neq n),
\]
and decreasing $G$-invariant clopen neighborhoods
\[
 X=V_0\supseteq V_1\supseteq\cdots,
 \qquad
 \bigcap_jV_j=F,
\]
such that every neighborhood of every point of $F$ meets
\[
 \mathcal A_j:=V_j\setminus V_{j+1}
\]
for all sufficiently large $j$.
\end{theorem}

\begin{proof}
We construct an ordered Bratteli diagram and a cocycle simultaneously. Let $B$ denote the infinite-path space of the resulting diagram. If $e_1<\cdots<e_k$ are the edges entering a vertex $v$, the word associated with $v$ is the list of their sources in this order. Conversely, a word specifies these incoming edges, with one edge for each occurrence of a letter.

For $v\in V^{(r)}$, let $\operatorname{Path}_r(v)$ be the set of finite paths from the root to $v$. Two such paths are ordered by their last differing edges: if $k$ is the largest level at which they differ, we compare their level-$k$ edges in the order on the edges entering their common range. For a finite path $p$, write $[p]\subseteq B$ for the cylinder of its infinite extensions, and put
\[
 h_r(v)=|\operatorname{Path}_r(v)|,
 \qquad
 \mathcal T_r=
 \{[p]:v\in V^{(r)},\ p\in\operatorname{Path}_r(v)\}.
\]
The ordered cylinders belonging to one vertex form its tower; the first and last cylinders are its base and top. At level zero there is one empty path and $\mathcal T_0=\{B\}$. During the induction, assigning a cocycle value means assigning a group element to a finite path, and hence a constant value on its cylinder in $B$. All finite-stage products are taken from left to right in the path order just defined.

Put $G_0=\{1\}$, let $V^{(0)}=\{v_0\}$ with $h_0(v_0)=1$, and set $d_0(v_0)=1$ and $Q_0=\{1\}$. At the beginning of stage $r$, maintain the following invariants.

\begin{enumerate}
\item The cocycle coordinates $c_0,\ldots,c_{r-1}$ have been specified on the levels of a finite Kakutani--Rokhlin partition $\mathcal T_r$. Write $c_{<r}=(c_0,\ldots,c_{r-1})$.

\item For every vertex $v\in V^{(r)}$, the label $d_r(v)\in G_r$ is the product of the assigned $c_{<r}$-values on $\operatorname{Path}_r(v)$ in tower order. The range of $d_r$ contains a finite set $Q_r$ which generates $G_r$.

\item Every word associated with a nonroot vertex contains every vertex of the preceding level, has length at least two, and all such words at one level have a common first vertex and a common last vertex.
\end{enumerate}

These conditions hold at $r=0$. Fix a nonempty finite generating set $P_r$ of $\Gamma_r$. For each $q\in Q_r$, \Cref{lem:word-product} gives a word over $V^{(r)}$ with $d_r$-product $q$. For each $p\in P_r$, it gives a word with $d_r$-product $1$. Use common prescribed first and last vertices for all these words. The disjoint union of the $Q_r$-indices and the $P_r$-indices defines $V^{(r+1)}$, with the corresponding words specifying their incoming edges. Each index gives a separate vertex, even when two words coincide. Both index sets are nonempty, so the new level has at least two vertices. Every word contains every old vertex and has length at least two.

In the path space $B$, the vertices of $V^{(r+1)}$ determine the next Kakutani--Rokhlin partition. Define the coordinate $c_r:B\to\Gamma_r$ on its tower levels as follows. On a tower indexed by $q\in Q_r$, put the identity at every level. On a tower indexed by $p\in P_r$, put the identity at every level except its top level, where the value is $p$. The product of $c_r$ along the first kind of tower is $1$, and along the second kind is $p$. The ordered concatenation rule for tower products makes the combined labels at level $r+1$ contain
\begin{equation}\label{eq:Qr}
 Q_{r+1}
 =\{(q,1):q\in Q_r\}\cup\{(1,p):p\in P_r\}.
\end{equation}
This set generates $G_r\times\Gamma_r=G_{r+1}$, proving the first two invariants at the next stage. The common endpoints and full occurrence of preceding vertices prove the third. Once $c_j$ is defined on a finite tower partition, all later partitions refine it, so its values are never changed.

The resulting Bratteli diagram is simple because the word associated with every new vertex contains every old vertex. The common first and last sources give unique minimal and maximal paths, so the order is proper. Every finite path cylinder has at least two extensions at the next level. Indeed, a path ending at a vertex $v\in V^{(r)}$ can be continued to each of at least two vertices of $V^{(r+1)}$, because the word associated with every new vertex contains $v$. Thus the infinite path space $B$ is nonempty, compact, metrizable, zero-dimensional, and has no isolated points; it is a Cantor space.

The Vershik map $S$ takes each nonmaximal path to its ordered successor and takes the unique maximal path to the unique minimal path, as in \cite{HPS}. The unions of top cylinders decrease to the maximal path, and the unions of base cylinders decrease to the minimal path; this gives continuity of $S$ and its inverse at those two paths. On all other paths continuity follows from the successor rule on cylinders. To check minimality directly, fix a cylinder determined by a path to level $r$. Every tower at level $r+1$ contains a level lying in that cylinder, since its associated word contains every level-$r$ vertex and traverses the corresponding tower in full. Every orbit traverses a full level-$(r+1)$ tower after leaving its initial tower. Hence every orbit meets the chosen cylinder. The tower partitions generate the topology, so $S$ is minimal.

Each $c_r$ is locally constant and hence continuous. A basic open cylinder in $G$ restricts only finitely many coordinates, so the map
\[
 c=(c_r)_r:B\longrightarrow G
\]
is continuous. If $b$ lies in the base of the level-$s$ tower associated with $v\in V^{(s)}$, then finite-path order is the base-to-top order, and the definition of $d_s(v)$ reads
\[
 d_s(v)=c_{<s}(b)c_{<s}(Sb)\cdots
 c_{<s}(S^{h_s(v)-1}b).
\]
For the skew product with multiplier $c_{<s}(Sb)$, this is the multiplier accumulated from $S^{-1}b$ to the top of the tower.

Fix $r\geq1$ and retain the tower partitions $\mathcal T_s$ for $s\geq r$. They are nested, generate the topology of $B$, and have top unions decreasing to the unique maximal path; moreover, $\mathcal T_r$ refines the partition into level sets of $c_{<r}:B\to G_r$. Let $d_{s,<r}(v)$ be the projection of $d_s(v)$ to $G_r$, hence the ordered $c_{<r}$-product along the level-$s$ tower $v$. Its range contains the projection of $Q_s$. By the recursion in \eqref{eq:Qr}, this projection contains $Q_r$, so these labels generate $G_r$ at every retained level.

Matui's finite-group criterion states that, over a Cantor minimal base with such tower partitions, generation by the ordered labels at every level is equivalent to minimality of the associated skew product \cite[Lemma~2.3, pp.~139--140]{Matui}. It gives minimality of
\begin{equation}\label{eq:finite-skew}
 T^{(r)}(b,g)=(Sb,gc_{<r}(Sb))
 \qquad\text{on }B\times G_r.
\end{equation}
The cocycle is evaluated at $Sb$, as in Matui's definition. For $b$ in the base of a level-$s$ tower $v$,
\[
 (T^{(r)})^{h_s(v)}(S^{-1}b,g)
 =\bigl(S^{h_s(v)-1}b,\;g\,d_{s,<r}(v)\bigr).
\]
For $r=0$, the group is trivial and the system is $(B,S)$.

Set
\[
 X=B\times G,
 \qquad
 T(b,g)=(Sb,gc(Sb)).
\]
This is a homeomorphism with inverse
\[
 T^{-1}(b,g)=\bigl(S^{-1}b,gc(b)^{-1}\bigr).
\]
For each $r$, the map
\[
 (b,g)\longmapsto\bigl(b,(g_j)_{j<r}\bigr)
 \quad\text{from }X\text{ onto }B\times G_r
\]
intertwines $T$ with $T^{(r)}$. Hence $(X,T)$ is the inverse limit of the minimal systems in \eqref{eq:finite-skew}. If $O\subseteq X$ is nonempty and open, choose $r$ and a nonempty open set $O_r\subseteq B\times G_r$ whose inverse image $O'$ is contained in $O$. The projection of every $T$-orbit meets $O_r$, and therefore every $T$-orbit meets $O'$. Thus $T$ is minimal.

Define
\[
 L_h(b,g)=(b,hg),
 \qquad
 \kappa_j(b,g)=g_j.
\]
Then $L_hT=TL_h$, the action is continuous and free, and
\[
 \kappa_j(L_h(b,g))=(hg)_j=h_jg_j=h_j\kappa_j(b,g).
\]

Fix compatible metrics $d_B$ on $B$ and $d_X$ on $X$. We next construct the partial transversal. For $n\neq0$, the graph of $S^n$ is closed in $B^2$ and has empty interior. Indeed, a nonempty open rectangle contains two points with the same first coordinate and distinct second coordinates, while a graph contains at most one such second coordinate. Hence
\[
 \mathcal R=\bigcup_{n\neq0}\operatorname{graph}(S^n)
\]
is meager. The Kuratowski--Mycielski theorem says that a meager relation on the square of a nonempty perfect Polish space admits a Cantor set with no related distinct points \cite[Theorem~19.1, p.~129]{Kechris}; see also \cite[Theorem~1, p.~141]{Mycielski}. Applying it to $\mathcal R$, we obtain a Cantor set $F_B\subseteq B$ such that distinct members of $F_B$ do not lie in one $S$-orbit. A minimal Cantor system has no periodic points, so the translates $S^nF_B$, $n\in\Z$, are pairwise disjoint.

The set $F_B$ has empty interior. Otherwise it would contain a nonempty clopen set $U$. Choose $b\in U$. The set $U\setminus\{b\}$ is nonempty and open because $B$ is a Cantor space, so density of the orbit of $b$ gives $S^nb\in U\setminus\{b\}$ for some $n\neq0$. This contradicts the choice of $F_B$. Since $F_B$ is closed, it is nowhere dense. Put
\[
 F=F_B\times G.
\]
The group $G$ is a Cantor space, so $F$ is Cantor and is invariant under every $L_h$. Since a skew iterate maps a full group fiber onto a full group fiber,
\[
 T^nF=S^nF_B\times G,
\]
and these sets are pairwise disjoint.

Finally, construct the nested clopen neighborhoods. Put $W_0=B$. Suppose $W_j$ is a clopen neighborhood of $F_B$. Choose a finite clopen partition $\mathcal R_j$ of $B$ with mesh below $2^{-j}$. If $C\in\mathcal R_j$ meets $F_B$, then $C\cap W_j$ is a neighborhood of a point of $F_B$. Nowhere density supplies a point in $(C\cap W_j)\setminus F_B$, and zero-dimensionality supplies a nonempty clopen subset $H_C$ contained in that difference. Let $H_j$ be the union of these finitely many sets and choose a clopen neighborhood $W_{j+1}$ of $F_B$ satisfying
\begin{equation}\label{eq:neighborhoods}
 W_{j+1}\subseteq
 (W_j\setminus H_j)\cap\{b:d_B(b,F_B)<2^{-j}\}.
\end{equation}
Compactness of $F_B$ and the clopen basis of $B$ guarantee such a choice. Equation \eqref{eq:neighborhoods} gives $\bigcap_jW_j=F_B$.

Set $V_j=W_j\times G$. These sets are clopen and $G$-invariant, and their intersection is $F$. Let $(b,g)\in F$ and let $U_B\times U_G$ be a product neighborhood. For every sufficiently large $j$, the member $C\in\mathcal R_j$ containing $b$ lies inside $U_B$, and the chosen set $H_C$ is contained in $W_j\setminus W_{j+1}$. Thus $(V_j\setminus V_{j+1})\cap(U_B\times U_G)$ is nonempty for all sufficiently large $j$.
\end{proof}

\section{Almost one-to-one extensions}\label{sec:almost-one-to-one}

A factor map from $(Y,H)$ onto $(X,T)$ is a continuous surjection $\pi:Y\to X$ satisfying $\pi H=T\pi$. It is almost one-to-one if the set of points $x\in X$ for which $\pi^{-1}(\{x\})$ is a singleton is dense in $X$. We now construct such extensions of the fixed system $(X,T)$, with every nondegenerate fiber homeomorphic to $D_K$.

\subsection{An observable with full cluster sets}\label{sec:observable}

Fix, once and for all, an index $a_j^0<N_j$ for each $j$. On the clopen set
\[
 \mathcal A_j=V_j\setminus V_{j+1}
\]
define
\begin{equation}\label{eq:observable}
 u_K(x)=p^K_{j,\kappa_j(x)(a_j^0)}.
\end{equation}
The sets $\mathcal A_j$ partition $X\setminus F$, so $u_K:X\setminus F\to D_K$ is continuous. Let
\[
 \Delta_F=\bigcup_{n\in\Z}T^nF.
\]
Each translate $T^nF$ is closed and nowhere dense; hence $\Delta_F$ is a meager $F_\sigma$ set.

\begin{lemma}[Full cluster set]\label{lem:full-cluster}
For every $f\in F$,
\[
 \bigcap_{U\ni f}
 \cl{u_K[U\setminus\Delta_F]}
 =D_K,
\]
where the intersection ranges over neighborhoods $U$ of $f$.
\end{lemma}

\begin{proof}
Only the reverse inclusion requires proof. Fix $y\in D_K$, a neighborhood $U$ of $f=(b,g)$, and $\varepsilon>0$. Choose a product neighborhood $U_B\times U_G$ of $f$ contained in $U$, where $U_G$ is a clopen cylinder for which there is an $r\in\N$ such that membership in $U_G$ is determined by the coordinates indexed by $j<r$.

The diameters of the cells tend uniformly to zero and each cell contains its representative. Hence, for all sufficiently large $j$, the set
\[
 \{p^K_{j,a}:a<N_j\}
\]
is an $\varepsilon$-net in $D_K$. Choose $j>r$ sufficiently large that this net condition holds and, by the choice of the neighborhoods $W_j$, $(W_j\setminus W_{j+1})\cap U_B\neq\varnothing$. Zero-dimensionality gives a nonempty clopen set
\[
 H\subseteq (W_j\setminus W_{j+1})\cap U_B,
\]
so $H\times U_G\subseteq \mathcal A_j\cap U$.

Choose $a<N_j$ with $d_{D_K}(p^K_{j,a},y)<\varepsilon$. Since coordinate $j$ is unrestricted by $U_G$, there is $g'\in U_G$ whose $j$th coordinate sends $a_j^0$ to $a$. The set $\bigcup_nS^nF_B$ is meager, whereas the nonempty open set $H$ is a Baire space. Choose
\[
 b'\in H\setminus\bigcup_{n\in\Z}S^nF_B
\]
and put $x=(b',g')$. Then $x\in U\cap\mathcal A_j$, while
\[
 \Delta_F=\left(\bigcup_{n\in\Z}S^nF_B\right)\times G
\]
gives $x\notin\Delta_F$. Finally, \eqref{eq:observable} yields
\[
 u_K(x)=p^K_{j,a},
\]
which lies within $\varepsilon$ of $y$. Since $U$ and $\varepsilon$ were arbitrary, $y$ belongs to every displayed closure.
\end{proof}

\subsection{The graph closure and its fibers}\label{sec:graph-closure}

For $x\in X\setminus\Delta_F$, every iterate $T^nx$ lies outside $F$, so we define the coding map $\nu_K:X\setminus\Delta_F\to D_K^{\Z}$ by
\[
 \nu_K(x)_n=u_K(T^nx),
 \qquad n\in\Z.
\]
Let
\begin{equation}\label{eq:YK}
 Y_K=
 \cl{\{(x,\nu_K(x)):x\in X\setminus\Delta_F\}}
 \subseteq X\times D_K^{\Z},
\end{equation}
and define
\[
 H_K(x,z)=(Tx,\sigma z),
 \qquad
 (\sigma z)_n=z_{n+1}.
\]
For $f\in F$ and $p\in D_K$, put
\[
 e_f^K(p)_0=p,
 \qquad
 e_f^K(p)_n=u_K(T^nf)\quad(n\neq0).
\]
This is well defined because $T^nf\notin F$ for $n\neq0$. Let $\pi_X:Y_K\to X$ be the first-coordinate projection, and write
\[
 (Y_K)_x:=\pi_X^{-1}(\{x\})
\]
for its fiber over $x$.

\begin{theorem}[Fibers and minimality]\label{thm:fibers}
The set $Y_K$ is compact, $H_K$ is a minimal homeomorphism, and $\pi_X$ is an almost one-to-one factor map. Its fibers are exactly
\[
 (Y_K)_x=
 \begin{cases}
  \{(x,\nu_K(x))\},&x\notin\Delta_F,\\[1mm]
  \{(x,\sigma^ne_f^K(p)):p\in D_K\},
  &\begin{gathered}
    x=T^nf\text{ for the unique}\\
    (n,f)\in\Z\times F.
   \end{gathered}
 \end{cases}
\]
If $x=T^nf$, the only sequence coordinate that depends on $p$ is the coordinate indexed by $-n$, since
\[
 \bigl(\sigma^ne_f^K(p)\bigr)_{-n}=p.
\]
The nondegenerate connected components of $Y_K$ are precisely the fibers over $\Delta_F$, and every such component is homeomorphic to $D_K$.
\end{theorem}

\begin{proof}
Compactness follows from \eqref{eq:YK}. The projection $\pi_X[Y_K]$ is compact and contains the dense set $X\setminus\Delta_F$, so it equals $X$. On the dense graph,
\[
 \nu_K(Tx)=\sigma\nu_K(x),
\]
so $T\times\sigma$ and its inverse preserve the closure. Hence $H_K$ is a homeomorphism.

If $x\notin\Delta_F$, then every $T^nx$ lies in the continuity domain of $u_K$. Coordinatewise continuity makes $\nu_K$ continuous at $x$, and the fiber over $x$ is a singleton.

Consider the fiber over $f\in F$. Suppose $x_i\in X\setminus\Delta_F$, $x_i\to f$, and $\nu_K(x_i)$ converges. The zeroth sequence coordinates converge, so $u_K(x_i)\to p$ for some $p\in D_K$. For $n\neq0$, the point $T^nf$ lies outside $F$, and continuity of $u_K$ at $T^nf$ gives
\[
 u_K(T^nx_i)\longrightarrow u_K(T^nf).
\]
Thus the limiting sequence is $e_f^K(p)$.

Conversely, fix $p\in D_K$ and choose a decreasing metric-ball base $(U_i)_i$ at $f$. By \Cref{lem:full-cluster}, there is
\[
 x_i\in U_i\setminus\Delta_F
 \quad\text{with}\quad
 d_{D_K}(u_K(x_i),p)<2^{-i}.
\]
Then $x_i\to f$ and $u_K(x_i)\to p$; the same coordinatewise argument gives
\[
 \nu_K(x_i)\longrightarrow e_f^K(p).
\]
Equivariance gives the fiber formula over every $T^nf$. The translates $T^nF$ are pairwise disjoint, so the representation of a point in $\Delta_F$ is unique. Since $\Delta_F$ is meager, $X\setminus\Delta_F$ is dense in $X$; by the fiber formula, it is exactly the set of points over which $\pi_X$ has a singleton fiber. Hence $\pi_X$ is almost one-to-one. The union of the singleton fibers is the defining graph, which is dense in $Y_K$. The identity $\pi_XH_K=T\pi_X$ follows from the definition of $H_K$.

To prove minimality, let $C\subseteq Y_K$ be nonempty, closed, and $H_K$-invariant. Its projection is a nonempty closed $T$-invariant subset of $X$, hence equals $X$. Over every $x\notin\Delta_F$ the fiber is a singleton, so $C$ contains the entire defining graph. That graph is dense in $Y_K$, and therefore $C=Y_K$.

Finally, the continuous image in the zero-dimensional space $X$ of any connected subset of $Y_K$ is a point. The fibers over $X\setminus\Delta_F$ are singletons. For $f\in F$, the map
\[
 D_K\longrightarrow (Y_K)_f,
 \qquad
 p\longmapsto(f,e_f^K(p)),
\]
is continuous, and evaluation at coordinate zero is its continuous inverse. Iterating $H_K$ gives the same conclusion over $T^nf$. Since $D_K$ is a nondegenerate continuum, each fiber over $\Delta_F$ is a maximal connected subset. These are all the nondegenerate connected components.
\end{proof}

\section{The Borel reduction}\label{sec:reduction}

\subsection{Asymptotic extension of conjugacies}\label{sec:extension}

The permutations from \Cref{lem:hall} act at finite scales. The next lemma isolates the exact asymptotic condition needed to extend their action across the fibers over $\Delta_F$.

\begin{lemma}[Asymptotic intertwining]\label{lem:extension}
Let $u_K$ and $u_L$ be the observables defined by \eqref{eq:observable} on the fixed data $(X,T,F)$. Suppose $R:D_K\to D_L$ and $\alpha:X\to X$ are homeomorphisms such that
\[
 \alpha T=T\alpha,
 \qquad
 \alpha[F]=F,
\]
and
\begin{equation}\label{eq:asymptotic}
 \lim_{\delta\downarrow0}
 \sup_{\substack{x\in X\setminus\Delta_F\\ d_X(x,F)<\delta}}
 d_{D_L}\bigl(u_L(\alpha x),R(u_K(x))\bigr)=0.
\end{equation}
Then the map on the dense defining graph
\[
 (x,\nu_K(x))\longmapsto(\alpha x,\nu_L(\alpha x))
\]
extends uniquely to a conjugacy from $(Y_K,H_K)$ to $(Y_L,H_L)$. Over $f\in F$ the extension is
\[
 (f,e_f^K(p))\longmapsto(\alpha f,e_{\alpha f}^L(Rp)),
\]
and equivariance determines it over every translate $T^nF$.
\end{lemma}

\begin{proof}
Fix compatible metrics on $Y_K$ and $Y_L$. Since $\alpha$ commutes with $T$ and preserves $F$, it also preserves $\Delta_F$; hence the graph map is well defined. Take a convergent sequence of points of the defining graph $(x_i,\nu_K(x_i))$. If the base limit $x$ lies outside $\Delta_F$, continuity of the two coding maps gives a unique target limit. Applying an iterate reduces every remaining case to a base limit $f\in F$.

By \Cref{thm:fibers}, the source limit has the form $(f,e_f^K(p))$ for a unique $p\in D_K$. Consequently,
\[
 \nu_K(x_i)\longrightarrow e_f^K(p),
 \qquad
 u_K(x_i)\longrightarrow p.
\]
Condition \eqref{eq:asymptotic} and continuity of $R$ imply
\[
 u_L(\alpha x_i)\longrightarrow R(p).
\]
For $n\neq0$, use $\alpha T^n=T^n\alpha$ and continuity of $u_L$ at $T^n\alpha f\notin F$ to obtain
\[
 u_L(T^n\alpha x_i)\longrightarrow u_L(T^n\alpha f).
\]
Thus the target sequences converge to $e_{\alpha f}^L(Rp)$. For every sequence in the defining graph that converges in $Y_K$, its images converge to a limit determined solely by the source limit.

We now construct the extension on the whole closure. Given $y\in Y_K$, choose graph points $y_i\to y$. Compactness of $Y_L$ gives a convergent subsequence of their images, and the calculation above shows that every convergent subsequence has the same limit. Hence the whole image sequence converges, independently of the chosen approximation; call the limit $\Phi(y)$.

If $y_i\to y$ but $\Phi(y_i)\not\to\Phi(y)$, pass to a subsequence whose distance from $\Phi(y)$ is bounded below by some $\eta>0$. Approximate each $y_i$ by a graph point $z_i$ within $2^{-i}$ whose image is within $\min\{2^{-i},\eta/3\}$ of $\Phi(y_i)$. Then $z_i\to y$, but the images cannot converge to $\Phi(y)$, contradicting the unique-limit calculation. Thus $\Phi$ is continuous.

Uniform continuity of $\alpha^{-1}$ carries sufficiently small neighborhoods of $F$ into sufficiently small neighborhoods of $F$. Substituting $x=\alpha^{-1}y$ in \eqref{eq:asymptotic} and using uniform continuity of $R^{-1}$ gives the same condition for $(\alpha^{-1},R^{-1})$. The inverse graph map therefore extends as well. The two extensions are inverse and commute with the dynamics on a dense set, hence everywhere.
\end{proof}

\subsection{The two implications}\label{sec:two-implications}

\begin{theorem}[Lower reduction]\label{thm:lower}
For $K,L\in\K(\Qcube)$,
\[
 K\homeo L
 \quad\Longleftrightarrow\quad
 (Y_K,H_K)\dynconj(Y_L,H_L).
\]
\end{theorem}

\begin{proof}
Assume $K\homeo L$. By \Cref{lem:measure-extension}, there is a measure-preserving homeomorphism $R:D_K\to D_L$. Choose the permutations $\pi_j$ supplied by \Cref{lem:hall}, put
\[
 h=(\pi_j)_j\in G,
 \qquad
 \alpha=L_h.
\]
The map $\alpha$ commutes with $T$, preserves $F$, and preserves every $\mathcal A_j$, since $V_j=W_j\times G$.

If $x\in\mathcal A_j$ and $a=\kappa_j(x)(a_j^0)$, then
\[
 \kappa_j(L_hx)(a_j^0)
 =(\pi_j\kappa_j(x))(a_j^0)
 =\pi_j(a).
\]
Therefore
\begin{equation}\label{eq:matching-estimate}
 \sup_{x\in\mathcal A_j}
 d_{D_L}\bigl(u_L(\alpha x),R(u_K(x))\bigr)
 \leq\varepsilon_j(R)
 \longrightarrow0.
\end{equation}
For every $J$, the clopen set $V_J$ is a neighborhood of the compact set $F$, so there is $\delta_J>0$ such that $d_X(x,F)<\delta_J$ implies $x\in V_J$. Any such $x\notin F$ belongs to a set $\mathcal A_j$ with $j\geq J$. Therefore
\[
 \sup_{\substack{x\in X\setminus\Delta_F\\ d_X(x,F)<\delta_J}}
 d_{D_L}\bigl(u_L(\alpha x),R(u_K(x))\bigr)
 \leq \sup_{j\geq J}\varepsilon_j(R)\longrightarrow0.
\]
This is condition \eqref{eq:asymptotic}. By \Cref{lem:extension}, $\alpha$ and $R$ induce a conjugacy $(Y_K,H_K)\to(Y_L,H_L)$.

Conversely, a conjugacy is a homeomorphism of phase spaces and therefore sends connected components to connected components. By \Cref{thm:fibers}, every nondegenerate connected component of $Y_K$ is homeomorphic to $D_K$, and every nondegenerate component of $Y_L$ is homeomorphic to $D_L$. Thus $D_K\homeo D_L$. Recovery from local cut points in \Cref{lem:local-cut} gives $K\homeo L$.

\end{proof}

\subsection{Borel uniformity and the fixed shift presentation}\label{sec:borel}

We complete the reduction by verifying that the object assignment is Borel.

Let $\bar r_K:D_K\to\Qcube_D$ be the embedding induced by $r_K$. Identify $D_K$ with $\bar r_K[D_K]$, identify each representative with its image under $\bar r_K$, and apply $\bar r_K$ coordinatewise to the sequence coordinate of $Y_K$. We retain the notation $D_K,u_K,\nu_K,Y_K$ for the resulting objects. Now $Y_K$ is a compact subset of the fixed compact space $E:=X\times\Qcube_D^{\Z}$, and $H_K$ is the restriction of $T\times\sigma$. The compact-valued maps $K\mapsto A_K$ and $K\mapsto D_K$ are Borel, as are the representatives in \eqref{eq:representative-borel}.

The system $(X,T)$, partial transversal $F$, sets $V_j$ and $\mathcal A_j$, and coordinate maps $\kappa_j$ are independent of $K$. For $x\in X\setminus F$, there is a unique $j$ with $x\in\mathcal A_j$, and on that Borel piece
\[
 u_K(x)=p^K_{j,\kappa_j(x)(a_j^0)}.
\]
By \eqref{eq:representative-borel}, the map $(K,x)\mapsto u_K(x)$ is Borel on $\K(\Qcube)\times(X\setminus F)$. Each section $u_K$ is continuous, as observed in \Cref{sec:observable}.

The fixed set $\Delta_F$ is a meager $F_\sigma$ subset of the Cantor space $X$. Choose a countable sequence $(x_m)_m$ dense in the Polish subspace $X\setminus\Delta_F$. For every $m\in\N$ and $n\in\Z$, the point $T^nx_m$ lies outside $F$, so $K\mapsto u_K(T^nx_m)$ is Borel. Consequently,
\begin{equation}\label{eq:dense-graph-points}
 \K(\Qcube)\longrightarrow E,
 \qquad K\longmapsto y_m(K):=(x_m,\nu_K(x_m))
\end{equation}
is Borel. Continuity of $\nu_K$ on $X\setminus\Delta_F$ and density of $(x_m)_m$ give
\[
 Y_K=\cl{\{y_m(K):m\in\N\}}.
\]

Let $(O_\ell)_\ell$ be a countable base of $E$. Then
\[
 Y_K\cap O_\ell\neq\varnothing
 \quad\Longleftrightarrow\quad
 \exists m\; y_m(K)\in O_\ell.
\]
The right-hand side is Borel in $K$. These intersection conditions generate the Borel structure of $\K(E)$, so $K\mapsto Y_K$ is Borel as a compact subset of the fixed compact metric space $E$.

To put the systems into the standard shift presentation, consider the fixed ambient homeomorphism
\[
 \widehat H=T\times\sigma:E\longrightarrow E,
 \qquad H_K=\widehat H|_{Y_K}.
\]
Fix a topological embedding $\iota:E\to\Qcube$ and define
\[
 \Theta(y)_n=\iota(\widehat H^ny),\qquad n\in\Z.
\]
The map $\Theta:E\to\Qcube^{\Z}$ is continuous, since each coordinate map is continuous, and it is injective, since its zeroth coordinate recovers $\iota(y)$. Compactness of $E$ makes it an embedding, and $\Theta\widehat H=\sigma\Theta$. Set
\[
 Z_K=\Theta[Y_K].
\]
Then $\Theta|_{Y_K}$ conjugates $H_K$ to $\sigma|_{Z_K}$, so $Z_K$ is shift invariant and minimal. The induced map
\[
 \K(E)\longrightarrow\K(\Qcube^{\Z}),\qquad A\longmapsto\Theta[A],
\]
is continuous in the Vietoris topologies. Composing it with the Borel map $K\mapsto Y_K$ proves that the map
\[
 \K(\Qcube)\longrightarrow\MinComp,
 \qquad K\longmapsto Z_K
\]
is Borel. By \Cref{thm:lower}, this map reduces homeomorphism on $\K(\Qcube)$ to $\cong_{\mathrm{MC}}$. Zielinski's theorem \cite[Theorem~1]{Zielinski}, the reduction just constructed, Li--Peng's upper bound \cite[Theorem~9.1]{LiPeng}, and the completeness of $\Egrp$ give the chain
\[
 \Egrp\leq_B\homeo\ \leq_B\cong_{\mathrm{MC}}\leq_B\Egrp.
\]
This proves the Borel bireducibility asserted in \Cref{thm:main}.

\section{Limitations}\label{sec:limitations}

The construction retains the compactum in the topology of its connected components. Each $Y_K$ is a cantoroid. Indeed, the union of its singleton connected components is the defining graph and is dense by \Cref{thm:fibers}. The factor map onto the Cantor space $X$ shows that $Y_K$ is infinite, and an infinite minimal compact system has no isolated points. The fibers over the Cantor set $F$ form an uncountable family of nondegenerate components. If $Y_K$ were tame, then for every $m\geq1$ only finitely many components would have diameter at least $1/m$. Every nondegenerate component belongs to one of these finite families, which would make the collection countable, a contradiction. Consequently, these phase spaces lie outside the class covered by Vejnar's Borel bound \cite[Theorem~4.6]{Vejnar}.

Our phase spaces vary with $K$ and contain copies of the Hilbert cube: the quotient map $q_K$ embeds each copy of $\Qcube$ in $D_K$, which in turn embeds as a component of $Y_K$. A further question is whether the universal degree can be realized by minimal homeomorphisms on a single phase space; Vejnar proposes the infinite-dimensional torus in \cite[Question~1.2]{Vejnar}. Peng's recent preprint treats the two-dimensional torus and gives nonclassifiability by countable structures \cite[Theorem~1.3]{PengTorus}. The fixed-space question here asks for the full degree $\Egrp$ and would require retaining the classification information while fixing the topology of the phase space.


\begin{thebibliography}{99}

\bibitem{BeckerKechris}
H.~Becker and A.~S.~Kechris,
\emph{The Descriptive Set Theory of Polish Group Actions},
London Mathematical Society Lecture Note Series, vol.~232,
Cambridge University Press, Cambridge, 1996.

\bibitem{BruinVejnar}
H.~Bruin and B.~Vejnar,
Classification of one dimensional dynamical systems by countable structures,
\emph{J. Symbolic Logic} \textbf{88} (2023), no.~2, 562--578,
\href{https://doi.org/10.1017/jsl.2022.67}{doi:10.1017/jsl.2022.67}.

\bibitem{CamerloGao}
R.~Camerlo and S.~Gao,
The completeness of the isomorphism relation for countable Boolean algebras,
\emph{Trans. Amer. Math. Soc.} \textbf{353} (2001), no.~2, 491--518,
\href{https://doi.org/10.1090/S0002-9947-00-02659-3}{doi:10.1090/S0002-9947-00-02659-3}.

\bibitem{DPS}
R.~J.~Deeley, I.~F.~Putnam, and K.~R.~Strung,
Non-homogeneous extensions of Cantor minimal systems,
\emph{Proc. Amer. Math. Soc.} \textbf{149} (2021), no.~5, 2081--2089,
\href{https://doi.org/10.1090/proc/15342}{doi:10.1090/proc/15342}.

\bibitem{Floyd}
E.~E.~Floyd,
A nonhomogeneous minimal set,
\emph{Bull. Amer. Math. Soc.} \textbf{55} (1949), no.~10, 957--960,
\href{https://doi.org/10.1090/S0002-9904-1949-09318-7}{doi:10.1090/S0002-9904-1949-09318-7}.

\bibitem{Gao}
S.~Gao,
\emph{Invariant Descriptive Set Theory},
Pure and Applied Mathematics (Boca Raton), vol.~293,
CRC Press, Boca Raton, FL, 2009.

\bibitem{GjerdeJohansen}
R.~Gjerde and \O.~Johansen,
$C^*$-algebras associated to non-homogeneous minimal systems and their $K$-theory,
\emph{Math. Scand.} \textbf{85} (1999), no.~1, 87--104,
\href{https://doi.org/10.7146/math.scand.a-13887}{doi:10.7146/math.scand.a-13887}.

\bibitem{Hall}
P.~Hall,
On representatives of subsets,
\emph{J. London Math. Soc.} (1) \textbf{10} (1935), no.~1, 26--30,
\href{https://doi.org/10.1112/jlms/s1-10.37.26}{doi:10.1112/jlms/s1-10.37.26}.

\bibitem{HPS}
R.~H.~Herman, I.~F.~Putnam, and C.~F.~Skau,
Ordered Bratteli diagrams, dimension groups and topological dynamics,
\emph{Internat. J. Math.} \textbf{3} (1992), no.~6, 827--864,
\href{https://doi.org/10.1142/S0129167X92000382}{doi:10.1142/S0129167X92000382}.

\bibitem{Kaya}
B.~Kaya,
The complexity of topological conjugacy of pointed Cantor minimal systems,
\emph{Arch. Math. Logic} \textbf{56} (2017), nos.~3--4, 215--235,
\href{https://doi.org/10.1007/s00153-017-0534-y}{doi:10.1007/s00153-017-0534-y}.

\bibitem{Kechris}
A.~S.~Kechris,
\emph{Classical Descriptive Set Theory},
Graduate Texts in Mathematics, vol.~156,
Springer-Verlag, New York, 1995.

\bibitem{LiPeng}
R.~Li and B.~Peng,
Isomorphism of pointed minimal systems is not classifiable by countable structures,
\emph{J. Math. Log.} (2026), published online 27 January 2026, article~2650001,
\href{https://doi.org/10.1142/S0219061326500017}{doi:10.1142/S0219061326500017}.

\bibitem{Matui}
H.~Matui,
Finite order automorphisms and dimension groups of Cantor minimal systems,
\emph{J. Math. Soc. Japan} \textbf{54} (2002), no.~1, 135--160,
\href{https://doi.org/10.2969/jmsj/1191593958}{doi:10.2969/jmsj/1191593958}.

\bibitem{Mycielski}
J.~Mycielski,
Independent sets in topological algebras,
\emph{Fund. Math.} \textbf{55} (1964), no.~2, 139--147,
\href{https://doi.org/10.4064/fm-55-2-139-147}{doi:10.4064/fm-55-2-139-147}.

\bibitem{OxtobyPrasad}
J.~C.~Oxtoby and V.~S.~Prasad,
Homeomorphic measures in the Hilbert cube,
\emph{Pacific J. Math.} \textbf{77} (1978), no.~2, 483--497,
\href{https://doi.org/10.2140/pjm.1978.77.483}{doi:10.2140/pjm.1978.77.483}.

\bibitem{PengTorus}
B.~Peng,
An anti-classification theorem for minimal homeomorphisms on the torus,
preprint (2025),
\href{https://arxiv.org/abs/2512.24031v1}{arXiv:2512.24031v1}.

\bibitem{RosendalZielinski}
C.~Rosendal and J.~Zielinski,
Compact metrizable structures and classification problems,
\emph{J. Symbolic Logic} \textbf{83} (2018), no.~1, 165--186,
\href{https://doi.org/10.1017/jsl.2017.39}{doi:10.1017/jsl.2017.39}.

\bibitem{vanMill}
J.~van Mill,
\emph{Infinite-Dimensional Topology: Prerequisites and Introduction},
North-Holland Mathematical Library, vol.~43,
North-Holland Publishing Co., Amsterdam, 1989.

\bibitem{Vejnar}
B.~Vejnar,
Classification complexity of chaotic systems,
\emph{Bull. Symbolic Logic} (2026), First View, 1--15, published online 17 April 2026,
\href{https://doi.org/10.1017/bsl.2026.10158}{doi:10.1017/bsl.2026.10158}.

\bibitem{Zielinski}
J.~Zielinski,
The complexity of the homeomorphism relation between compact metric spaces,
\emph{Adv. Math.} \textbf{291} (2016), 635--645,
\href{https://doi.org/10.1016/j.aim.2015.11.051}{doi:10.1016/j.aim.2015.11.051}.

\end{thebibliography}
\end{document}